\documentclass[11pt]{amsart}
\usepackage{amssymb,amsmath,amsthm}
\usepackage[margin=2.6cm]{geometry}
\usepackage[shortlabels]{enumitem}

\newtheorem{theorem}{Theorem}
\newtheorem{lemma}[theorem]{Lemma}
\newtheorem{proposition}[theorem]{Proposition}
\newtheorem{claim}{Claim}

\newcommand{\cU}{\mathcal{U}}
\newcommand{\cl}{\operatorname{cl}}

\title{A counterexample to a problem on de Groot dual iterations}
\author{Tomoo Yokoyama}
\address{Department of Mathematics, Saitama University, 255 Shimo-Okubo, Sakura-ku, Saitama 338-8570, Japan}
\address{Department of Mathematics and Statistics, McMaster University, 1280 Main Street West, Hamilton, Ontario L8S 4K1, Canada}
\address{The Fields Institute for Research in Mathematical Sciences, 222 College Street, Toronto, Ontario M5T 3J1, Canada}
\email{tyokoyama@rimath.saitama-u.ac.jp}
\date{\today}

\begin{document}

\begin{abstract}
We prove that there is a topology $\tau$ such that $\tau^{ddd} \neq (\tau \wedge \tau^{dd})^d$ (i.e.\ the answer for Problem~1.8 [M.M.~Kov\'ar, On iterated de Groot dualizations of topological spaces, Topology Appl. 146--147 (2005) 83--89] is negative).
\end{abstract}

\maketitle

\section{Introduction}

De Groot, Strecker and Wattel studied the compactness operator and showed that applying it twice gives back the original topology for locally compact Hausdorff spaces and metrizable spaces \cite{DSW}.
De Groot, Herrlich, Strecker and Wattel studied the compactness operator, which interchanges the roles of closed subsets and compact subsets \cite{DHSW}.
For a $T_1$ space $(X, \tau)$, every subset is saturated, and so the compactness operator gives the de Groot dual topology $\tau^d$ of $\tau$, which is called the cocompact topology in domain theory \cite{GL, L11}.
The equality $\tau^{dd} = \tau$ holds for any stably compact space $(X, \tau)$ \cite{GL, L11}.
Lawson and Mislove asked which topologies arise as de Groot dual topologies and whether iterating the de Groot dual terminates after finitely many steps \cite[Problem~540]{LM}.
It is shown that $\tau^{dddd} = \tau^{dd}$ for any topology $\tau$, and so at most four topologies arise \cite{K03}.
It was also asked whether every topology in a certain class arises as a de Groot dual topology \cite[Question~3.9]{K03}, and a negative answer was given in \cite{Y09}.
In \cite{K05}, it is proved that $\tau^d = (\tau \vee \tau^{dd})^d$ for any topology $\tau$.
In \cite[Problem~1.8]{K05}, Kov\'ar asked whether the analogous equality $\tau^{ddd} = (\tau \wedge \tau^{dd})^d$ holds for any topology $\tau$.
Here the meet $\tau \wedge \tau'$ of topologies $\tau$ and $\tau'$ on a set is the topology $\tau \cap \tau'$.
Note that the inclusion $\tau^{ddd} \subseteq (\tau \wedge \tau^{dd})^d$ holds for any topology $\tau$ (Lemma~\ref{lem:incl}).
In this paper, we construct a counterexample for this question.
This shows that the join and the meet behave differently.

\subsection{Notation}

Now, let us define some notations.
For sets $A$ and $B$ with $A \cap B = \emptyset$, we write $A \sqcup B$ for the union $A \cup B$.
For sets $A$ and $B$, we write $A \setminus B$ for the difference, and we write $A - B$ for $A \setminus B$ when $B \subseteq A$.

Let $(X, \tau)$ be a topological space.
Define the specialization preorder $\leq_\tau$ for $\tau$ by $x \leq_\tau y$ if and only if $x \in \cl_\tau(y)$.
A subset $A \subseteq X$ is $\leq_\tau$-upper if $y \in A$ whenever $x \in A$ and $x \leq_\tau y$.
A subset $A \subseteq X$ is $\tau$-saturated if $A$ is an intersection of $\tau$-open subsets.
A subset is $\tau$-saturated if and only if it is $\leq_\tau$-upper.
The set $\Phi_\tau$ of all compact saturated subsets in $\tau$ is closed under finite unions, and it is a closed base of a topology, denoted by $\tau^d$ and called the de Groot dual topology of $\tau$.

\subsection{Statement of the main result}

Now we construct the counterexample.
Denote by $\mathbb N$ the set of positive integers.
An ultrafilter on $\mathbb N$ is free if it contains all cofinite subsets.
Let $\mathbb N^*$ be the set of free ultrafilters on $\mathbb N$.
By \cite[Theorem~7.5]{J}, the set $\mathbb N^*$ is non-empty.
Fix a point $z$ and define the set $X$ as follows:
\[
X := \{z\} \sqcup \mathbb N \sqcup (\mathbb N^* \times \mathbb N)
\]
For $\cU \in \mathbb N^*$, we call $\{\cU\} \times \mathbb N$ the group of $\cU$.
Let $\tau$ be the family consisting of $\emptyset$ and all subsets of the form
\[
\{z\} \sqcup D \sqcup \bigsqcup_{\cU \in S} (\{\cU\} \times C_\cU)
\]
where $S$ is a subset of $\mathbb N^*$, the subset $C_\cU$ is a cofinite subset of $\mathbb N$ for each $\cU \in S$, and the subset $D$ is an element of $\bigcap_{\cU \in S} \cU$.
Here $\bigcap_{\cU \in \emptyset} \cU := 2^{\mathbb N}$.
The following is the main result of this paper.

\begin{theorem}\label{thm:main}
The family $\tau$ is a topology on $X$ such that $\tau^{ddd} \subsetneq (\tau \wedge \tau^{dd})^d$.
\end{theorem}

\section{Proof of the main result}

We use the following elementary fact.

\begin{lemma}[{see \cite[Section~0]{K02}}]\label{lem:opposite}
For any topological space $(X, \tau)$, the specialization preorder $\leq_{\tau^d}$ is the reverse of $\leq_\tau$.
\end{lemma}

By this lemma, we have the following observation.

\begin{lemma}\label{lem:incl}
Let $(X, \tau)$ be a topological space.
Then the specialization preorders $\leq_{\tau^{dd}}$ and $\leq_{\tau \wedge \tau^{dd}}$ coincide with $\leq_\tau$.
Moreover, $\tau^{ddd} \subseteq (\tau \wedge \tau^{dd})^d$.
\end{lemma}

\begin{proof}
Applying Lemma~\ref{lem:opposite} twice, the specialization preorder $\leq_{\tau^{dd}}$ coincides with $\leq_\tau$.
Put $\sigma := \tau \wedge \tau^{dd}$.

\begin{claim}
$\leq_\sigma$ coincides with $\leq_\tau$.
\end{claim}

\begin{proof}
Fix any $y \in X$.
Since $\sigma \subseteq \tau$, we have $\cl_\tau(y) \subseteq \cl_\sigma(y)$.
Conversely, the subset $\cl_\tau(y) = \{x \in X \mid x \leq_\tau y\} = \{x \in X \mid x \leq_{\tau^{dd}} y\} = \cl_{\tau^{dd}}(y)$ is closed in both $\tau$ and $\tau^{dd}$, and so it is $\sigma$-closed.
Hence $\cl_\sigma(y) = \cl_\tau(y)$.
\end{proof}

The previous claim implies that a subset is $\tau^{dd}$-saturated if and only if it is $\sigma$-saturated.
Since $\sigma \subseteq \tau^{dd}$, every $\tau^{dd}$-compact subset is $\sigma$-compact.
Therefore $\Phi_{\tau^{dd}} \subseteq \Phi_\sigma$, which implies $\tau^{ddd} \subseteq \sigma^d$ (cf.\ the proof of \cite[Theorem~1.4]{K05}).
\end{proof}

By construction, we have the following observation.

\begin{lemma}\label{lem:topology}
The family $\tau$ is a topology on $X$ satisfying the following relation:
\[
\{\{z\}\} \sqcup \{\{z, p\} \mid p \in \mathbb N\} \sqcup \{\{z\} \sqcup D \sqcup (\{\cU\} \times \mathbb N) \mid \cU \in \mathbb N^*, D \in \cU\} \sqcup \{X - \{q\} \mid q \neq z \in X\} \subseteq \tau
\]
\end{lemma}

\begin{proof}
Fix any $q \neq z$.
The subset $X - \{q\}$ contains $z$, it contains all but at most one point of each group, and $\mathbb N \setminus \{q\} \in \cU$ for any $\cU \in \mathbb N^*$.
Hence $X - \{q\}$ is $\tau$-open.
Other relations are straightforward.
\end{proof}

Put $\rho := \tau^{dd}$ and $M := \tau \wedge \rho$.
By Lemma~\ref{lem:incl}, we have $\tau^{ddd} \subseteq M^d$.
Since every element of $\Phi_M$ is closed in $M^d$, it suffices to show that $\{z\} \cup \mathbb N \in \Phi_M$ and that no element of $\Phi_\rho$ contains $\{z\} \cup \mathbb N$.
For this purpose, we compute $\Phi_\tau$, $\tau^d$, $\rho$, and $M$ in Lemmas~\ref{cl:order}--\ref{cl:M}.

\begin{lemma}\label{cl:order}
For any $p \neq q \in X$, we have $p \leq_\tau q$ if and only if $q = z$.
\end{lemma}

\begin{proof}
Fix any $p \in X$.
Since any non-empty $\tau$-open subset contains $z$, we have $p \leq_\tau z$.
Lemma~\ref{lem:topology} implies that $p \not\leq_\tau q$ for any $q \in X - \{p, z\}$.
\end{proof}

\begin{lemma}\label{cl:Phitau}
The family $\Phi_\tau$ consists of $\emptyset$ and all subsets of the form
\[
\{z\} \sqcup F \sqcup E
\]
where $F$ is a finite subset of $\mathbb N$ and $E$ is a subset of $\mathbb N^* \times \mathbb N$ which meets only finitely many groups.
\end{lemma}

\begin{proof}
First, we demonstrate the following statement.

\begin{claim}
If $K$ is a non-empty element of $\Phi_\tau$, then $K$ is of the above form.
\end{claim}

\begin{proof}
Let $K$ be a non-empty element of $\Phi_\tau$.
By Lemma~\ref{cl:order}, the point $z$ is the largest element for $\leq_\tau$, and so $z \in K$.
By Lemma~\ref{lem:topology}, the $\tau$-open subsets $\{z\} \sqcup \mathbb N \sqcup (\{\cU\} \times \mathbb N)$ for any $\cU \in \mathbb N^*$ cover $X$, and each of them meets only one group.
Hence $K$ meets only finitely many groups, say $\{\cU_1\} \times \mathbb N, \dots, \{\cU_n\} \times \mathbb N$.

Assume that $K \cap \mathbb N$ is infinite.
Then there are infinite subsets $A_0, A_1, \dots, A_n$ of $\mathbb N$ such that $K \cap \mathbb N = \bigsqcup_{j = 0}^n A_j$.
Since each $\cU_i$ contains at most one of $A_0, A_1, \dots, A_n$, there is $j \in \{0, 1, \dots, n\}$ such that $A_j \notin \cU_i$ for any $i \in \{1, \dots, n\}$.
Put $A := A_j$.
Then $\mathbb N - A \in \bigcap_{i \in \{1, \dots, n\}} \cU_i$.
By Lemma~\ref{lem:topology}, the $\tau$-open subsets $\{z\}$, $\{z, p\}$ for any $p \in \mathbb N$ and $\{z\} \sqcup (\mathbb N - A) \sqcup (\{\cU_i\} \times \mathbb N)$ for $i = 1, \dots, n$ cover $K$, and each $p \in A$ lies only in $\{z, p\}$, which contradicts the compactness of $K$.
\end{proof}

Conversely, let $K = \{z\} \sqcup F \sqcup E$ be a subset of the above form.
Fix any $\cU \in \mathbb N^*$ such that $E$ meets $\{\cU\} \times \mathbb N$, and put $E_\cU := E \cap (\{\cU\} \times \mathbb N)$.
Fix any $\tau$-open cover $\mathcal V$ of $\{z\} \cup E_\cU$.
Take $V \in \mathcal V$ meeting $E_\cU$.
By the definition of $\tau$, we have $z \in V$, and $(\{\cU\} \times \mathbb N) \setminus V$ is finite.
Hence $(\{z\} \cup E_\cU) \setminus V$ is finite, and so finitely many elements of $\mathcal V$ cover $\{z\} \cup E_\cU$.
Thus $\{z\} \cup E_\cU$ is $\tau$-compact.
Since $E$ meets only finitely many groups, the subset $K$ is the union of $\{z\} \cup F$ and finitely many subsets of the form $\{z\} \cup E_\cU$, and so $K$ is $\tau$-compact.
Since $z$ is the largest element for $\leq_\tau$, every subset containing $z$ is $\leq_\tau$-upper.
Hence $K$ is $\tau$-saturated.
\end{proof}

\begin{lemma}\label{cl:taud}
The topology $\tau^d$ consists of $\emptyset$, $X$, and all subsets of the form
\[
(\mathbb N - F) \sqcup ((\mathbb N^* \times \mathbb N) - E)
\]
where $F$ is a finite subset of $\mathbb N$ and $E$ is a subset of $\mathbb N^* \times \mathbb N$ which meets only finitely many groups.
\end{lemma}

\begin{proof}
By Lemma~\ref{cl:Phitau}, the intersection of a non-empty subfamily of $\Phi_\tau$ belongs to $\Phi_\tau$.
Hence the closed subsets of $\tau^d$ are $X$ and the elements of $\Phi_\tau$.
Taking complements of the subsets in Lemma~\ref{cl:Phitau}, we obtain the lemma.
\end{proof}

\begin{lemma}\label{cl:rho}
The topology $\rho = \tau^{dd}$ consists of $\emptyset$ and all subsets of the form
\[
\{z\} \sqcup B \sqcup \bigsqcup_{\cU \in \mathbb N^*} (\{\cU\} \times C_\cU)
\]
where $B$ is a subset of $\mathbb N$ and the subset $C_\cU$ is a cofinite subset of $\mathbb N$ for each $\cU \in \mathbb N^*$.
\end{lemma}

\begin{proof}
By Lemma~\ref{lem:opposite} and Lemma~\ref{cl:order}, for any $p \neq q \in X$, we have $p \leq_{\tau^d} q$ if and only if $p = z$.
Hence the $\tau^d$-saturated subsets are $X$ and the subsets not containing $z$.
By Lemma~\ref{cl:taud}, the only $\tau^d$-open subset containing $z$ is $X$, and so $X$ is $\tau^d$-compact.

\begin{claim}\label{cl:phitaud}
$\Phi_{\tau^d}$ consists of $X$ and the subsets not containing $z$ which meet each group in a finite set.
\end{claim}

\begin{proof}
By the above, it suffices to show that a subset $K$ not containing $z$ is $\tau^d$-compact if and only if $K$ meets each group in a finite set.

Suppose that $K \cap (\{\cU\} \times \mathbb N)$ is infinite for some $\cU \in \mathbb N^*$.
By Lemma~\ref{cl:taud}, the $\tau^d$-open subsets $X - (\{z\} \cup (\{\cU\} \times (\mathbb N - \{n\})))$ for any $n \in \mathbb N$ cover $K$, and each of them contains at most one point of $\{\cU\} \times \mathbb N$.
Hence $K$ is not $\tau^d$-compact.

Conversely, suppose that $K$ meets each group in a finite set.
By Lemma~\ref{cl:taud}, every non-empty $\tau^d$-open subset contains all points of $K$ except finitely many points of $\mathbb N$ and the points of $K$ in finitely many groups.
Hence $K$ is $\tau^d$-compact.
\end{proof}

Since the family in Claim~\ref{cl:phitaud} is closed under intersections of non-empty subfamilies, it is the family of $\rho$-closed subsets.
Taking complements, we obtain the lemma.
\end{proof}

\begin{lemma}\label{cl:M}
The topology $M = \tau \wedge \rho = \tau \wedge \tau^{dd}$ consists of $\emptyset$ and all subsets of the form
\[
\{z\} \sqcup C \sqcup \bigsqcup_{\cU \in \mathbb N^*} (\{\cU\} \times C_\cU)
\]
where $C$ is a cofinite subset of $\mathbb N$ and the subset $C_\cU$ is a cofinite subset of $\mathbb N$ for each $\cU \in \mathbb N^*$.
\end{lemma}

\begin{proof}
Let $U$ be a subset of this form.
By Lemma~\ref{cl:rho}, the subset $U$ is $\rho$-open.
Since $C \in \bigcap_{\cU \in \mathbb N^*} \cU$, the subset $U$ is $\tau$-open.
Conversely, let $U$ be a non-empty $M$-open subset.
By Lemma~\ref{cl:rho}, there are $B \subseteq \mathbb N$ and cofinite subsets $C_\cU \subseteq \mathbb N$ such that $U = \{z\} \sqcup B \sqcup \bigsqcup_{\cU \in \mathbb N^*} (\{\cU\} \times C_\cU)$.
Since $U$ is $\tau$-open and meets every group, we have $B \in \bigcap_{\cU \in \mathbb N^*} \cU$.
Assume that $\mathbb N - B$ is infinite.
By \cite[Lemma~7.2 and Theorem~7.5]{J}, there is $\cU \in \mathbb N^*$ with $\mathbb N - B \in \cU$ and so $B \notin \cU$, which contradicts $B \in \bigcap_{\cU \in \mathbb N^*} \cU$.
\end{proof}

\begin{lemma}\label{lem:PhiM}
$\{z\} \cup \mathbb N \in \Phi_M$.
\end{lemma}

\begin{proof}
By Lemma~\ref{cl:M}, every $M$-open subset containing $z$ contains all but finitely many points of $\{z\} \cup \mathbb N$, and so $\{z\} \cup \mathbb N$ is $M$-compact.
By Lemma~\ref{lem:incl} and Lemma~\ref{cl:order}, the point $z$ is the largest element for $\leq_M$, and so $\{z\} \cup \mathbb N$ is $M$-saturated.
This implies $\{z\} \cup \mathbb N \in \Phi_M$.
\end{proof}

\begin{lemma}\label{lem:Phirho}
No element of $\Phi_\rho$ contains $\{z\} \cup \mathbb N$.
\end{lemma}

\begin{proof}
By Lemma~\ref{cl:rho}, the $\rho$-open subsets $X - (\mathbb N - \{p\})$ for any $p \in \mathbb N$ cover $X$, and each of them contains at most one point of $\mathbb N$.
Hence every element of $\Phi_\rho$ meets $\mathbb N$ in a finite set, and so no element of $\Phi_\rho$ contains $\{z\} \cup \mathbb N$.
\end{proof}

Lemmas~\ref{lem:PhiM} and \ref{lem:Phirho} imply the following statement.

\begin{proposition}\label{prop:closed}
The subset $\{z\} \cup \mathbb N$ is closed in $(\tau \wedge \tau^{dd})^d$ but is not closed in $\tau^{ddd}$.
\end{proposition}

Lemmas~\ref{lem:incl} and \ref{lem:topology} and Proposition~\ref{prop:closed} complete the proof of Theorem~\ref{thm:main}.

\subsection*{Acknowledgments}
The author was partially supported by JSPS KAKENHI Grant Number JP24K06733 and acknowledges the hospitality of the Fields Institute for Research in Mathematical Sciences.

\subsection*{Declaration of generative AI and AI-assisted technologies in the manuscript preparation process}
Claude Opus 5.5 was used to develop ideas for the proof of Theorem~\ref{thm:main} in response to prompts from the author.
The author verified the final argument and takes full responsibility for the mathematical content of this paper.

\bibliographystyle{amsplain}
\bibliography{CKP}

\providecommand{\bysame}{\leavevmode\hbox to3em{\hrulefill}\thinspace}
\providecommand{\MR}{\relax\ifhmode\unskip\space\fi MR }
\providecommand{\MRhref}[2]{%
  \href{http://www.ams.org/mathscinet-getitem?mr=#1}{#2}
}
\providecommand{\href}[2]{#2}
\begin{thebibliography}{10}

\bibitem{DHSW}
J.~de~Groot, H.~Herrlich, G.~E. Strecker, and E.~Wattel, \emph{Compactness as
  an operator}, Compositio Math. \textbf{21} (1969), 349--375.

\bibitem{DSW}
J.~de~Groot, G.~E. Strecker, and E.~Wattel, \emph{The compactness operator in
  general topology}, General Topology and its Relations to Modern Analysis and
  Algebra, {II} ({P}roc. {S}econd {P}rague {T}opological {S}ympos., 1966)
  (Prague), Academia, 1966, pp.~161--163.

\bibitem{GL}
J.~Goubault-Larrecq, \emph{De {G}root duality and models of choice: angels,
  demons and nature}, Math. Structures Comput. Sci. \textbf{20} (2010),
  169--237.

\bibitem{J}
T.~Jech, \emph{Set {T}heory}, {T}hird {M}illennium ed., Springer Monographs in
  Mathematics, Springer, Berlin, 2003.

\bibitem{K02}
M.~M. Kov{\'a}r, \emph{Sequence of dualizations of topological spaces is
  finite}, Proceedings of the 9th {P}rague {T}opological {S}ymposium, {P}rague,
  {C}zech {R}epublic, {A}ugust 19--25, 2001 (Toronto), Topology Atlas, 2002,
  pp.~171--179.

\bibitem{K03}
\bysame, \emph{At most 4 topologies can arise from iterating the de {G}root
  dual}, Topology Appl. \textbf{130} (2003), 175--182.

\bibitem{K05}
\bysame, \emph{On iterated de {G}root dualizations of topological spaces},
  Topology Appl. \textbf{146--147} (2005), 83--89.

\bibitem{L11}
J.~Lawson, \emph{Stably compact spaces}, Math. Structures Comput. Sci.
  \textbf{21} (2011), 125--169.

\bibitem{LM}
J.~D. Lawson and M.~Mislove, \emph{Problems in domain theory and topology},
  Open Problems in Topology (J.~van Mill and G.~M. Reed, eds.), North-Holland,
  Amsterdam, 1990, pp.~349--372.

\bibitem{Y09}
T.~Yokoyama, \emph{A counterexample for some problem for de {G}root dual
  iterations}, Topology Appl. \textbf{156} (2009), 2224--2225.

\end{thebibliography}

\end{document}